\documentclass[12pt, reqno]{amsart}

\usepackage[utf8]{inputenc}
\usepackage[T1]{fontenc}
\usepackage{tikz,tikz-3dplot}
\usepackage{amsmath,amsfonts,amssymb,amsmath,latexsym,mathrsfs}
\usepackage{shuffle}
\usepackage[all]{xy}
\usepackage{stackengine}
 
\usepackage{enumerate}

\usepackage{hyperref}
\usepackage{tikz-cd} 

\usepackage{comment}
\usepackage{url}
\usepackage{tikz}

\usepackage{xfrac}

\newtheorem{theorem}{Theorem}[section]

\newtheorem{proposition}[theorem]{Proposition}
\newtheorem{definition}[theorem]{Definition}

\newtheorem{remark}[theorem]{Remark}

\newtheorem{lemma}[theorem]{Lemma} 

\newtheorem{example}[theorem]{Example} 

\newcommand{\Z}{ {\mathbb Z} }
\newcommand{\C}{ {\mathbb C} }
\newcommand{\QZ}{ {\mathbb Q}/\mathbb{Z} }
\newcommand{\K}{ {\Bbbk} }

\begin{document}

\title{Conjugacy quandles, enveloping groups and representation categories} 
 
\author{Mohamad \textsc{Maassarani} }
\maketitle
\begin{abstract}Two finite non-isomorphic quandles can share isomorphic enveloping groups and hence equivalent tensor categories of complex finite dimensional representations. We prove that this is not possible for finite conjugacy quandles of groups. We show that,  for $G$ and $H$ finite groups, the following statements are equivalent : $Conj(G)$ is isomorphic to $Conj(H)$, the enveloping groups of $Conj(G)$ and $Conj(H)$ are isomorphic, the categories of finite dimensional complex representations of $Conj(G)$ and $Conj(H)$ are tensor equivalent. We also prove that $Conj(G)$ and $Conj(H)$ are isomorphic if and only if $\vert G \vert=\vert H \vert$ and $G$ and $H$ have isoclinic CP covers.
\end{abstract}
\section*{Introduction and main results}
 A quandle is a set $Q$ equipped with a binary operation satisfying some axioms. They first appeared in \cite{DJ} and \cite{Ma} as invariants of knots. They also emerge in singularity theory \cite{Br}, classification of Hopf algebras \cite{AG}, set-theoretic solutions of the Yang-Baxter equation (\cite{lebVen}, \cite{JP}) and other domains.\\\\
Quandles can for instance be constructed from groups. For a group $G$, the conjugacy quandle $Conj(G)$ of $G$ is the set $G$ equipped with the binary operation $g\triangleright h=ghg^{-1}$. This allows to define a notion of quandle linear representation as introduced in \cite{rep} : a quandle representation is a quandle morphism $\rho$ from a quandle $Q$ to $Conj(GL(V))$  for some vector space $V$. Meaning $\rho(x\triangleright y)=\rho(x)\rho(y)\rho(x)^{-1}$. Group representations are examples of quandle representations of conjugacy quandles. \\\\
The category $Rep(Q)$ of finite dimensional representations  over $\C$ of a quandle $Q$ is naturally a tensor category. It is tensor equivalent to the category of finite dimensional representation over $\C$ of a group $G(Q)$ known as the enveloping group of the quandle. Two non-isomorphic finite quandles can share isomorphic enveloping groups and hence tensor equivalent representation categories. Here we prove that this is not possible if we restrict ourselves to conjugacy quandles of finite groups. We show that for two finite groups $G$ and $H$, $Conj(G)$ is isomorphic to $Conj(H)$ if and only if the enveloping groups of $Conj(G)$ and $Conj(H)$ are isomorphic if and only if the categories of finite dimensional complex representations of $Conj(G)$ and $Conj(H)$ are tensor equivalent.\\\\
The second question we consider is under what assumption $G$ and $H$ (finite) have isomorphic conjugacy quandles. It is shown in \cite{MM}, that two isoclinic groups of the same order have isomorphic conjugacy quandles. It is also proved that two groups having trivial Bogomolov multiplier and isomorphic conjugacy quandles are isoclinic. Here we relate the question to CP covers of the groups (related to the Bogomolov multiplier). We show that $G$ and $H$ finite have isomorphic conjugacy quandles if and only if $\vert G\vert =\vert H \vert$ and $G$ and $H$ has isoclinic CP covers. We note that a finite group may have different CP covers but they are isoclinic and isoclinism is a transitive relation. \\\\
In section $1$, we collect definitions of objects and results from the literature used to prove the main results. Proofs of the main results are in section $2$.

\section{Reminders}

\subsection{Quandles, quandle morphisms}
\begin{definition}
 A quandle is a set $Q$ equipped with a binary operation $\triangleright:Q\times Q \to Q$  satisfying the following :
\begin{itemize}
\item[-] $x\triangleright x=x$ for $x\in Q$.
\item[-] $x \triangleright( y\triangleright z)= (x \triangleright y) \triangleright (x \triangleright z)$, for $x,y,z \in Q$. 
\item[-] For all $x,y \in Q$ there exists a unique $z\in Q$, such that $x \triangleright z=y$.
\end{itemize}
\end{definition}
\begin{definition}
 A quandle morphism is a map between two quandles $(Q,\triangleright_Q)$ and $(Q' ,\triangleright_{Q'})$ such that $f(z \triangleright_Q w)=f(z) \triangleright_{Q'} f(w)$, for $z,w \in Q$. A quandle isomorphism is a bijective quandle morphism.
\end{definition}
\begin{definition}
For a group $G$, the conjugacy quandle $Conj(G)$ of $G$ is a quandle consisting of the set $G$ equipped with the binary operation $x\triangleright y= xyx^{-1}$  for $x,y\in G$.
\end{definition}
A group morphism $f:G\to H$  is a quandle morphism with respect to the conjugacy quandle structure just defined. 

\subsection{Inner automorphism group and orbits}
It follows from the definition of a quandle, that for $x\in Q$ the map $L_x :Q\to Q,y\mapsto x\triangleright y$ is a quandle isomorphism.
\begin{definition}
\item[1)]The inner automorphism group $Inn(Q)$ of a quandle $Q$, is the subgroup of the group of bijections of $Q$ generated by the set $\{L_x\}_{x\in Q}$.
\item[2)] The orbits of a quandle $Q$ are the orbits of the natural action of $Inn(Q)$ on $Q$.
\end{definition}
\begin{proposition}
If $Q=Conj(G)$ for some group $G$, then $Inn(Q)=Inn(G)$ and the orbits of $Q$ are the conjugacy classes of $G$.
\end{proposition}
\begin{definition}
Let $Q$ and $Q'$ be quandles. The product of the quandles $Q$ and $Q'$ is the quandle $Q\times Q'$ whose underlying set is $Q\times Q'$ and binary operation given by :
$$(x,x')\triangleright (y,y')=(x\triangleright y,x'\triangleright y')$$ 
for all pairs $(x,x'), (y,y')$ in $Q\times Q'$.
\end{definition}
\begin{proposition}\label{orpro}
For a finite quandle $X$ denote by $o_X$ the number of orbits of $X$. If $Q$ and $Q'$ are finite quandles then :
$$ o_{Q\times Q'}=o_Q\times o_{Q'}.$$
\end{proposition}
\begin{proof}
for $X$ a quandle and $x\in X$, denote by $O_x$ the orbit of $x$ in $X$. We will first prove that for $(x,x')\in Q\times Q'$, we have $O_{(x,x')}=O_x\times O_{x'}$. Take $(x,x')\in Q\times Q'$ the orbit of $(x,x')$ is the set of elements of the form $(L_{x_n}\times L_{x_n'}) \circ \cdots \circ (L_{x_1}\times L_{x_1'})(x,x')$ for $x_i\in Q$, $x_i'\in Q'$ and $n$ varying. It is clear that $O_{(x,x')}\subset O_x\times O_{x'}$. By taking $x_1=\cdots=x_n=x$, we get that $\{x\}\times O_{x'}\subset O_{(x,x')}$. Now for $y'\in O_{x'}$, the elements $(L_{x_n}\times L_{y'}) \circ \cdots \circ (L_{x_1}\times L_{y'})(x,y')$ belong to $O_{(x,x')}$ and define the set $O_{x}\times \{y'\}$. It follows that $O_{(x,x')}=O_x\times O_{x'}$. Let $x_1,\dots,x_k$ be representatives of the orbits of $Q$ and $x_1',\dots,x_l'$ be representatives of the orbits of $Q'$. We have $o_Q=k$, $o_{Q'}=l$ and $\{x_1,\dots,x_k\}\times \{x_1',\dots,x_l'\}$ is a set  of representatives of the orbits of $Q\times Q'$. Hence $o_{Q\times Q'}=lk$. This proves the proposition. 
\end{proof}
\subsection{Lovász's theorem and quandles}
\begin{definition}
 \item[1)] A relational structure of type $(k)$ $($$k$ a positive integer$)$ is a pair $A=(X,R)$ where $X$ is a set and $R\subseteq X^k$. It is finite if the set $X$ is finite.
\item[2)] A homomorphism $f:(X,R_X)\to (Y,R_Y)$ of structures of type $(k)$ is a map $f:X\to Y$ such that, $(x_1,\dots,x_k)\in R_X$ implies $(f(x_1),\dots,f(x_k))\in R_Y$. 
\item[3)] An isomorphism is a bijective homomorphism whose inverse is also a homomorphism, equivalently a bijection $f$ with $(x_1,\dots,x_k)\in R_X\Leftrightarrow(f(x_1),\dots,f(x_k))\in R_Y$.
\end{definition}
For two relational structures $X,Y$ of the same type we will write $Hom(X,Y)$ for the set of homomorphisms from $X$ to $Y$ and write $X\cong Y$ if there is an isomorphism between $X$ and $Y$.  
\begin{theorem}[\cite{Lov}]
Let $A,B$ be finite relational structures of type $(k)$. If $\vert Hom(X,A) \vert=\vert Hom(X,B) \vert$ for every finite structure $X$ of type $(k)$, then $A\cong B$.
\end{theorem}
\begin{definition}
For $Q$ a quandle, we define a relational structure $RS_Q$ of type $(3)$, by the pair $(Q,R)$ with $R=\{(x,y,x\triangleright y) \:\vert x,y \in Q \} \subset Q^3$.
\end{definition}
\begin{proposition}
Let $Q$ and $Q'$ be two quandles.
\item[1)] A homomorphism $RS_Q \to RS_{Q'}$ is a quandle morphism.
\item[2)] An isomorphism $RS_Q\to RS_{Q'}$ is a quandle isomorphism.
\item[3)] If $Q$ and $Q'$ are finite and for any finite relational structure $X$ of type $(3)$ $\vert Hom(X,RS_Q) \vert =\vert Hom(X,RS_{Q'}) \vert$ then $Q$ and $Q'$ are isomorphic as quandles.
\end{proposition}
\begin{definition}
The trivial quandle $T_n$ is the set $\{1,\dots,n\}$ equipped with the binary operation $i\triangleright j=j$ for all $i,j \in \{1,\dots,n\}$.
\end{definition}
\begin{proposition}
\item[1)] For $Q,Q'$ two quandles and $X$ a relational structure of type $(3)$ :
$$ Hom(X,RS_{Q\times Q'})=Hom(X,RS_Q)\times Hom(X,RS_{Q'}).$$
\item[2)] Let $X$ be a finite relational structure of type $(3)$. Denote by $r_X$ the number of equivalence classes of the equivalence relation generated by  $z\sim y$ for $(x,y,z) \in R_X$. We have $$\vert Hom(X,RS_{T_n}) \vert =n^{r_X}.$$
\item[3)] For $Q$ a finite quandle and $X$ as in $2)$ : 
$$ \vert Hom(X,RS_{T_n\times Q}) \vert=n^{r_X}\vert Hom(X,RS_Q)\vert.$$
\end{proposition}
\subsection{Isoclinism and CP covers}
For $G$ a group denote by $Z(G)$ the center of $G$, by $G'$ the derived subgroup of $G$ and by $[-,-]$ the commutator map $G\times G \to G,(g,h)\mapsto ghg^{-1}h^{-1}$. The commutator map induces a commutator map $G/Z(G)\times G/Z(G) \to G',(\bar x,\bar y)\mapsto [x,y]$, where $\bar x$ and $\bar y$ are the classes of $x,y\in G$. The induced map will also be denoted by $[-,-]$.
\begin{definition}
Two groups $G$ and $H$ are isoclinic if there exists a pair of isomorphisms $(\alpha,\psi)$, $\alpha :G/Z(G)\to H/Z(H)$, $\psi: G'\to H'$ such that the following diagram commutes :
$$\begin{tikzcd}
G/Z(G)\times G/Z(G)\arrow{r}{\alpha \times \alpha}\arrow{d}{[-,-]} &H/Z(H)\times H/Z(H) \arrow{d}{[-,-]} \\ 
G' \arrow{r}{\psi}  & H' 
\end{tikzcd} $$  
\end{definition}
\begin{definition}
Let $\pi :G \to H$ be a surjective group morphism with central kernel. $\pi$ defines a central extension. 
\item[1)] Such extension is commutativity preserving $($CP$)$ if for every $h,h'\in H$ with $h,h'$ commuting, $h$ and $h'$ can be lifted to commuting elements of $G$.
\item[2)] Such extension is stem if $ker(\pi)\subset G'$.
\end{definition}
\begin{remark}
For a central CP extension any lifts of commuting elements commute.
\end{remark}
\begin{definition}
For $G$ a finite group the Bogomolov multiplier $B_0(G)$ of $G$ is the subgroup of classes of $H^2(G,\QZ)$ that gives trivial classes after restriction to $H^2(A,\QZ)$ for any abelian subgroup $A$ of $G$.
\end{definition}
\begin{remark}
The Bogomolov multiplier of a finite group is finite.
\end{remark}
\begin{definition}
A CP cover of $G$ finite, is a group $\tilde G$ with a surjection to $G$ such that the corresponding extension is a central stem CP extension and with kernel isomorphic to $B_0(G)$.
\end{definition}
\begin{remark}
A CP cover of $G$ finite, is finite.
\end{remark}
\begin{theorem}[\cite{Jez}]
Any finite group has a CP cover and two CP covers of a given finite group are isoclinic. 
\end{theorem}
\subsection{Enveloping group}\label{S14}

\begin{definition}
The enveloping group $G(Q)$ of a quandle $Q$ is the group defined by generators and relations :
$$G(Q)=\langle e_x, \:x \in Q \vert e_xe_ye_x^{-1}=e_{x\triangleright y} , \text{ for } x,y\in Q\rangle.$$
\end{definition}
The enveloping group is also called : the associated group, adjoint group or structure group. The group $G(Q)$ is infinite since word length (length of a generator is $1$ and the inverse of such element has length $-1$) induces a non trivial morphism $G(Q)\to \mathbb{Z}$. 
 
\begin{proposition}
 \item[1)] The map $\varphi_Q : Q \to G(Q)$ mapping $x\in Q$ to the corresponding generator is a quandle morphism if we endow $G(Q)$ with the conjugacy quandle structure.
\item[2)]If $f:Q\to Conj(G)$ is a quandle morphism then there is a unique group morphism $f_{G(Q)}:G(Q)\to G$ such that the following diagram commutes :
$$\begin{tikzcd}
G(Q) \arrow{r}{f_{G(Q)}} &G  \\ 
Q \arrow{u}{\varphi_Q} \arrow{ru}{f} & 
\end{tikzcd} $$
 \end{proposition}

\begin{proposition}\label{cent}
Denote by $A(G)$ the enveloping group of $Conj(G)$ for $G$ a finite group.
\item[1)] We have a morphism $\pi : A(G)\to G$ mapping $e_g \to g$
\item[2)] The kernel of $\pi$ is central and is a finitely generated abelian group.
\item[3)] The central extension $\pi$ is a CP extension.
\end{proposition}
\begin{proof}
The identity $G\to G$ is a quandle morphism. By the universal property of $\varphi_{Conj(G)} : Conj(G)\to A(G)$, we have a group morphism $\pi :A(G) \to G$ with $\pi\circ\varphi_{Conj(G)}=\mathrm{id}_G$. It follows that $\pi(e_g)=g$. This proves $1)$. Take $x\in ker(\pi)$. It follows from the definition of $A(G)$ that for $g\in G$ :
$$xe_gx^{-1}=e_{h_{g,x}}$$
for some $h_{g,x}$ in $G$ and hence $\pi(xe_gx^{-1})=h_{g,x}$. Now since $x$ is in the kernel of $\pi$ we have that $\pi(xe_gx^{-1})=\pi(e_g)=g$. This proves $h_{g,x}=g$ and hence by the last centered equation $x$ lies in the center of $A(G)$. This proves that the kernel of $\pi$ is central. Since $G$ is finite the kernel of $\pi$ has finite index in a finitely generated group and is abelian. Hence it is a finitely generated abelian group. This proves $2)$. Take $g$ and $g'$ two commuting elements of $G$. $e_g$ and $e_g'$ are lifts of $g$ and $g'$ to $A(G)$. We have $[e_g,e_{g'}]=e_ge_{g'}e_g^{-1}e_{g'}^{-1}=e_{gg'g^{-1}}e_{g'}^{-1}=e_{g'}e_{g'}^{-1}=1.$ This proves $3)$.
\end{proof}

\begin{proposition}\label{abder}
Let $A(G)$ be the enveloping group of $Conj(G)$ for $G$ finite.
\item[1)] The abelianisation $A(G)^{ab}$ of $A(G)$ is isomorphic to the free abelian group on the set of conjugacy classes of $G$ and the abelianisation maps can be identified to the morphism mapping $e_g$ to the conjugacy class of $g$.
\item[2)] The derived subgroup $A(G)'$ of $A(G)$ is finite. It consists of the torsion elements of $A(G)$.
\end{proposition}
\begin{proof}
$1)$ can be proved by manipulating the presentation of $A(G)$. Since $A(G)^{ab}$ is free abelian all torsion elements of $A(G)$ belong to $A(G)'$. Hence, to prove $2)$ we only need to prove that $A(G)'$ is finite for $G$ finite. But this is true since Schur theorem for the derived group states that if the center of a group has finite index (see proposition \ref{cent}) then the derived group is finite. 
\end{proof} 
 \begin{lemma}
A finitely generated abelian group admits a faithful finite dimensional representation over $\mathbb{C}$.
\end{lemma}
\begin{proof}
A finitely generated abelian group is a product of cyclic groups. A cyclic group admits a faithful $1$-dimensional unitary representation. One can construct a "product representation" from individual representations of the cyclic groups.
\end{proof}
\begin{proposition}\label{repfait}
Let $G$ be a finite group. The enveloping group $A(G)$ of $Conj(G)$ admits a faithful finite dimensional representation over $\mathbb{C}$.
\end{proposition}
\begin{proof}
Denote by $Z$ the kernel of $\pi$ of proposition \ref{cent}. As we have seen in proposition \ref{cent} $Z$ is a finitely generated abelian group and has finite index in $A(G)$. By the previous lemma, $Z$ admits a faithful finite dimensional representation $\rho$. Since $Z$ has finite index, the induced representation $Ind_{Z}^{A(G)} \rho$ is finite dimensional. Since $\rho$ is faithful the induced representation is also faithful. This proves the proposition.
\end{proof}
More generally, the enveloping group $G(Q)$ of a finite quandle $Q$ is a central extension of $Inn(Q)$. One can prove analogues of the last two propositions for $G(Q)$. In fact $G(Q)$ for $Q$ finite embeds into $GL_n(\Z)$ for some $n$. We borrowed the last two propositions from \cite{MM1}.
\begin{proposition}[\cite{MM1}]\label{torBog}
For $G$ a finite group, denote by $Z$ the kernel of $\pi$ in proposition \ref{cent} and by $Tor(Z)$ the torsion subgroup of $Z$.  We have $Z\cap A(G)'=Tor(Z)$ and $Tor(Z)$ is isomorphic to $B_0(G)$. 
\end{proposition}
\subsection{Quandle linear representation}
\begin{definition}
A linear representation of a quandle $Q$ over a vector space $V$ is a quandle morphism $\rho: Q \to Conj(\mathrm{GL}(V))$, i.e. : 
$$\rho(x\triangleright y)=\rho(x) \rho(y) \rho(x)^{-1},$$
for all $x,y \in Q$.
\end{definition} 
We define intertwining operators and equivalence of quandle representations as for groups.\\\\
By the universal property of the enveloping group, any linear representation $\rho : Q\to GL(V)$ of a quandle $Q$ extends to a group representation $\rho_{G(Q)} : G(Q) \to GL(V)$ such that the following diagram commutes :

$$\begin{tikzcd}
G(Q) \arrow{r}{\rho_{G(Q)}} &GL(V)  \\ 
Q \arrow{u}{\varphi_Q} \arrow{ru}{\rho} & 
\end{tikzcd} $$ 
\begin{proposition}\label{correspondencerep}
 \item[1)] We have a one to one correspondence between quandle representations of $Q$ and group representations of $G(Q)$ given by $\rho \mapsto \rho_{G(Q)}$.
\item[2)] If $h$ is an intertwining operator between $\rho$ and $\rho'$, then $h$ is an intertwining operator between $\rho_{G(Q)}$ and $\rho'_{G(Q)}$. An intertwining operator $h$ between $ \rho_{G(Q)}$ and $\rho'_{G(Q)}$ is an intertwining operator between $\rho$ and $\rho'$.
 \end{proposition}
\begin{proof}
$1)$ follows from the universal property and the fact that a group representation of $G(Q)\to GL(V)$ composed by $\varphi_Q$ gives a quandle representation $Q\to GL(V)$. We leave $2)$ for the reader.
\end{proof}
For $Q$ a quandle, denote by $Rep(Q)$ the category whose objects are finite dimensional representation of $Q$ over $\C$ and morphisms are intertwining operators. As for groups one can construct the tensor product of two quandle representation using the diagonal morphism $Q\to Q\times Q$. $Rep(Q)$ has naturally an associativity and a symmetric commutativity constraint. It also has a unit object, the representation $Q\to GL(\C),x\mapsto \mathrm{id}_\C$.  $Rep(Q)$ is hence naturally a tensor category. The last proposition proves that $Rep(Q)$ and $Rep(G(Q))$, the category of finite dimensional representations over $\C$ of $G(Q)$, are isomorphic. This category isomorphism is a tensor equivalence.
\begin{proposition}
For $Q$ a quandle, $Rep(Q)$ and $Rep(G(Q))$ are tensor equivalent.
\end{proposition}
\subsection{Tannakian categories and representations}
One can refer to \cite{DM} for the definitions of : tensor categories, tensor functors, rigid abelian tensor categories, tensor equivalence. We note that in \cite{DM} a tensor category is automatically symmetric and we follow this convention. In this subsection $\K$ is a field. Let $Vec_\K$ be the tensor category of finite dimensional vector spaces over $\K$. We give the following definition from \cite{DM}.

\begin{definition}
A rigid abelian tensor category $C$ with $End(\textbf{1})\simeq \K$ is a neutral Tannakian category over $\K$ if it admits an exact faithful $\K$-linear tensor functor $w:C\to Vec_\K$. Any such functor is said to be a fibre functor for $C$ over $\K$.
\end{definition}
An isomorphism of tensor functors is a natural isomorphism between two tensor functors compatible with the tensor structures (see \cite{DM} for the definition of a morphism of tensor functors).
\begin{theorem}[\cite{wi}]\label{fibf}
If $\K$ is an algebraically closed field and $C$ is a neutral Tannakian category over $\K$, then two fiber functors for $C$ over $\K$ are isomorphic. 
\end{theorem}
\begin{example}
For $G$ a group the category $Rep(G)$ of finite dimensional representation of $G$ over $\K$ with fiber functor the forgetful functor $w_G : Rep(G)\to Vec_\K$ assigning to a representation the vector space of the representation is a neutral Tannakian category over $\K$.
\end{example}
We will see an affine group scheme over $\K$ as a representable functor from the category $Alg$ of commutative $\K$-algebras to the category of groups. By representable we mean that the functor is isomorphic to $Hom_{Alg}(A,-)$ for some $A\in Alg$. A morphism of affine group schemes is hence a natural transformation between two functors.\\\\
Let $V$ be a finite dimensional $\K$ vector space. One can define an affine group scheme $GL_V$ over $\K$, whose $R$-points are :
$$ GL_V(R) =Aut_R(V\otimes_\K R),$$
for $R$ a $\K$-algebra. A finite dimensional representation of a affine group $G$ over $V$, a finite dimensional $\K$-vector space, is a morphism $r:G\to GL_V$. An intertwining operator between $r:G\to GL_V$ and $r':G\to GL_W$ is a $\K$-linear map $f:V\to W$ such that :
$$(f\otimes \mathrm{id}_R)\circ r(g)=r'(g)\circ (f\otimes \mathrm{id}_R),$$
for every $\K$-algebra $R$ and every $g \in  G(R)$.
\begin{example}
For $G$ an affine group scheme over $\K$, the category $Rep(G)$ whose objects are finite dimensional representations over $\K$ and morphisms are intertwining operators, is a rigid abelian tensor category with $End(\textbf{1})\simeq \K$. The forgetful functor $w_G : Rep(G)\to Vec_\K$ assigning to $r:G\to GL_V$ the vector space $V$, is a fiber functor over $\K$. Hence, $Rep(G)$ is naturally a neutral Tannakian category over $\K$.
\end{example}
Let $G$ and $H$ be two affine groups schemes over $\K$ and $f:G\to H$ a morphism. One can assign to $r:H\to GL_V$ a representation $f^*(r)=r\circ f$. This gives a tensor functor $F_f : Rep(H)\to Rep(G)$ such that $w_H=w_G\circ F_f$. 
\begin{proposition}[\cite{DM}]\label{morten}
Let $G$ and $H$ be as before the proposition. The correspondence $f\to F_f$ is a bijection between morphisms $f:G\to H$ and tensor functors $F : Rep(H)\to Rep(G)$ such that $w_H=w_G\circ F$.
\end{proposition}
\begin{definition}
Let $C$ be a tensor category and $w:C\to Vec_\K$ a tensor functor. For $R$ a $\K$-algebra denote by $\phi_R$ the functor $Vec_\K\to Mod_R, V\mapsto V\otimes_\K R$ where $Mod_R$ is the category of $R$-modules. We define $\underline{Aut}^\otimes(w)$ to be the functor of $\K$-algebras such that  $\underline{Aut}^\otimes(w)(R)$ is the set of tensor functors isomorphisms $\phi_R\circ w \to \phi_R \circ w$.
\end{definition}
 
\begin{theorem}[\cite{DM}]\label{tenseq}
Let $C$ be a rigid abelian tensor category with $End(1)\simeq \K$ for $\K$ a field and let $w$ be a fiber functor for $C$ over $\K$.
\item[1)] The functor of $\K$-algebras $G_C=\underline{Aut}^\otimes(w)$ is an affine group scheme over $\K$.
\item[2)] We have a tensor equivalence $C\to Rep(G_C)$ sending $X$ to the representation $r : G_C \to GL_{w(X)}$ corresponding to the natural action of $G_C(R)$ on $w(X)\otimes_\K R$ for $R$ a $\K$-algebra and sending $f:X\to Y$ to $w(f)$.
\end{theorem}

\subsection{Pro-algebraic completion}
As in the previous subsection $\K$ is a field. We will give the construction of the algebraic completion of a group over $\K$ using the Tannakian formalism. This completion has various construction as discussed in \cite{MAG}.

\begin{definition}
Let $G$ be a group. An algebraic completion of $G$ over $\K$ is a pair $(\hat{G},\iota)$, where $\hat{G}$ is an affine group scheme over $\K$ and $\iota : G\to \hat{G}(\K)$ is a group morphism such that : for any group morphism $f:G\to H(\K)$ with $H$ an affine groups scheme over $\K$, there exists a unique morphism $\hat{f} : \hat{G}\to H$ satisfying $\hat{f}_\K\circ \iota = f$ where $\hat{f}_\K$ is the group morphism induced on $\K$ points by $f$.
\end{definition}
\begin{proposition}
Algebraic completions if they exist are unique up to isomorphism.
\end{proposition}
 \begin{proof}
Follows from the universal property.
\end{proof}
Let $G$ be a group. Denote by $C_G$ the category of finite dimensional representations of $G$ over $\K$. It is a neutral Tannakian category over $\K$ with fiber functor the forgetful functor, that we will denote $w_G$. For $g\in G$, the collection of isomorphisms $\{\rho(g)\}_{\rho \in C}$ define a tensor isomorphism of the fiber functor $w_G$. This gives us a group morphism $\iota : G \to \underline{Aut}^\otimes(w_G)(\K)$. Set $G^{alg}= \underline{Aut}^\otimes(w_G)$ and denote by $C_{G^{alg}}$ the category of finite dimensional representation of the affine group scheme $G^{alg}$ over $\K$. Let $\iota^* : C_{G^{alg}} \to C_G$ be the functor mapping a representation $r : G^{alg}\to GL_V$ to $r_\K\circ \iota$, where $r_\K$ is the representation induced by $r$ on $\K$-points, and $\iota^*(f)=f$ for $f$ a morphism. Finally we will denote by $F_G:C_G \to C_{G^{alg}}$ the tensor equivalence of theorem \ref{tenseq}.
\begin{proposition}\label{iota}
\item[1)] $\iota^* \circ F_G=\mathrm{id}_{C_G}$.
\item[2)] $F_G\circ \iota^*=\mathrm{id}_{C_{G^{alg}}}$.
\end{proposition}
\begin{proof}
The fact that $\iota^* \circ F_G$ is the identity on objects follows from the definition of $\iota$ and $F_G$. It is easy to check that $\iota^* \circ F_G$ is the identity of morphisms. It is also easy to see that $F_G\circ \iota^*$ is the identity on morphisms. Since $\iota^*$ is a left inverse for the equivalence $F_G$, we have that $\iota^*$ is a quasi-inverse of $F_G$. In particular $\iota^*$ is fully faithful. Set $u=F_G\circ \iota^*$. It follows from $1)$ that $\iota^*\circ u=\iota^*$. Hence, for $r\in C_{G^{alg}}$, $\iota^*(u(r))=\iota^*(r)$. Now $\mathrm{id}_V$, where $V$ is the vector space of $r$, is an isomorphism $\iota^*(u(r))\to \iota^*(r)$. Since $\iota^*$ is fully faithful, $\mathrm{id}_V$ is an isomorphism $u(r)\to r$. This proves that $u(r)=r$. We have completed the proof of $2)$.
\end{proof}
\begin{proposition}
Let $H$ be an affine group scheme over $\K$. For $R$ a $\K$-algebra and $x,y \in H(R)$ with $x\neq y$ there exists a finite dimensional representation $r$ of $H$ such that $r(x)\neq r(y)$.
\end{proposition}
\begin{proof}
Recall that an affine group scheme over $\K$ is algebraic if its coordinate algebra is finitely generated over $\K$. By \cite[§3.3]{wat}, $H$ is the inverse limit of algebraic group schemes $H_i$, with projections $\pi_i:H\to H_i$, and by \cite[§3.4]{wat} each $H_i$ admits a closed embedding $r_i:H_i\to GL(V_i)$ with $V_i$ finite-dimensional. Let $x\neq y$ in $H(R)$. Since $H(R)=\varprojlim H_i(R)$, the elements $x$ and $y$ are determined by their images under the $\pi_i$, so $\pi_i(x)\neq\pi_i(y)$ for some $i$. Because $r_i$ is a closed embedding, it is injective on $R$-points, so $r_i(\pi_i(x))\neq r_i(\pi_i(y))$. Then $r=r_i\circ\pi_i$ is a finite-dimensional representation of $H$ with $r(x)\neq r(y)$.
\end{proof}
\begin{theorem}
For $G$ a group, the pair $(G^{alg}, \iota)$ is an algebraic completion of $G$ over $\K$.
\end{theorem} 
\begin{proof}
We will show that the pair in the theorem possess the universal property. Let $H$ be an affine group scheme and $f: G \to H(\K)$ be a group morphism. Denote by $f^*$ the tensor functor $C_H \to C_G, r\mapsto r_\K \circ f $, where $r_\K$ is the representation $r$ restricted to $\K$-points and where $C_H$ is the category of finite dimensional representations of $H$ over $\K$. Assume that there exist $g: G^{alg} \to H$ such that $g_\K\circ \iota =f$, where $g_\K$ is the morphism on $\K$-point induced by $g$. Denote by $g^*$ the tensor functor $C_H\to C_{G^{alg}},r \mapsto r\circ g $ induced by $g$. We have that $\iota^*\circ g^*=f^*$. Since the functor $F_G$ is invertible (proposition \ref{iota}) the last equation is equivalent to $F_G \circ \iota^*\circ g^*=F_G\circ f^*$ which is equivalent by $2)$ of proposition \ref{iota} to $g^*=F_G\circ f^*$. Since $F_G\circ f^*$ commute with the fiber functor, by proposition \ref{morten}, there exists a unique morphism $g : G^{alg}\to H$ such that $g^*=F_G\circ f^*$. This settles the uniqueness of $g$ and proves the existence of $g :G^{alg}\to H$ such that $g^*=F_G\circ f^*$. As discussed before the last equation is equivalent to $\iota^*\circ g^*=f^*$. In particular, we have a $g$ such that for any finite dimensional representation $r:H \to GL_V$, $r_\K\circ g_\K \circ \iota=r_\K\circ f$, where the subscript $\K$ is for restriction to $\K$-points. It follows from the last proposition that $g_\K\circ \iota=f$. Indeed, if $g_\K\circ \iota(x)\neq f(x)$ for some $x\in G$, there exists a finite dimensional representation $r_x$ of $H$ such that $r_x(g_\K\circ \iota(x))\neq r_x(f(x))$ which contradicts the equality $r_\K\circ g_\K \circ \iota=r_\K\circ f$. This proves the existence of $g$ such that $g_\K\circ \iota=f$. We have seen that $g$ is unique. We hence have proved that $(G^{alg},\iota)$ has the universal property.
\end{proof}
Let $Alg_\K$ be the category of $\K$-algebras. Since $G^{alg}$ is an affine group scheme over $\K$, $G^{alg}$ as a functor is isomorphic to $Hom_{Alg_{\K}}(A,-)$ for some Hopf algebra $A$. Without loss of generality, we will assume that $G^{alg}=Hom_{Alg_{\K}}(A,-)$. One can think of this assumption as if we replaced the pair $(G^{alg},\iota)$ by the isomorphic pair $(Hom_{Alg_\K}(A,-), \iota')$ for the corresponding $\iota'$. For $S\subset A$ set :
 $$V(S)=\{x\in Hom_{Alg_{\K}}(A,\K) \vert x(s)=0 \:\text{for all}\: s\in S\}.$$ Recall that 
\begin{definition}
The Zariski topology on $G^{alg}(\K)$ is the topology for which the closed sets are exactly the sets $V(S)$ for $S\subset A$. 
\end{definition}
\begin{lemma}
Set $I=\cap_{x\in \iota(G)} \ker(x)$. $I$ is a Hopf ideal of $A$ and $V(I)$ is the closure of $\iota(G)$ in $G^{alg}(\K)$ for the Zariski topology.
\end{lemma}
\begin{proof}
It is clear that $\iota(G)\subset V(I)$. Now, assume that $V(S)$ contains $\iota(G)$. It follows from the definition of $V(S)$ that $x(S)=\{0\}$ for all $x\in \iota(G)$. Hence, $S \subset I$ and $V(I)\subset V(S)$. This proves that $V(I)$ is the smallest closed set containing $\iota(G)$. Therefore, $V(I)$ is the closure of $\iota(G)$ in $G^{alg}(\K)$ for the Zariski topology. We will prove that $I$ is a Hopf ideal. Since $\ker(x)$ is an ideal for the algebra structure of $A$, $I$ is an ideal for the algebra structure of $A$. The counit $\varepsilon$ of $A$ correspond to the identity of $G^{alg}(\K)$ and hence is in the image of $\iota(G)$. Therefore, $I\subset \ker(\varepsilon)$ and $\varepsilon(I)=0$. Let $\Delta$ be the comultiplication of $A$. For $x,y\in G^{alg}(\K)$ the product $xy$ is given by $xy=\mu\circ (x\otimes y)\circ \Delta$, where $\mu :\K\otimes_\K \K \to \K$ is the multiplication. Since $\mu$ is an isomorphism and for $s\in I$ and $x,y\in \iota(G)$ $xy(s)=0$, we get that $(x\otimes y) \Delta(s)=0$. Therefore $\Delta(s) \in \ker(x)\otimes A + A\otimes \ker(y)$ for all $x,y\in \iota(G)$. The intersection of the subspaces containing $\Delta(s)$ over all pairs $(x,y)$ of $\iota(G)$ is $I\otimes A +A\otimes I$. We have proved that $I$ is a coideal. To finish the proof, we still have to show that $S(I)\subset I$ for $S$ the antipode. For an element of $x\in G^{alg}(\K)$ the inverse of $x$ is $x\circ S$ and $S^2=\mathrm{id}_A$. Hence: $$S(I)=\cap_{x\in \iota(G)} S(\ker(x))=\cap_{x\in \iota(G)} \ker(x\circ S^{-1})=\cap_{x\in \iota(G)} \ker(x^{-1})=I.$$
This completes the proof of the lemma.
\end{proof}
\begin{proposition}
The set $\iota(G)$ is dense in $G^{alg}(\K)$ with respect to the Zariski topology.
\end{proposition}
\begin{proof}
Let $I$ be as in the previous lemma. $A/I$ is a Hopf $\K$-algebra, hence the functor $H=Hom_{Alg_{\K}}(A/I,-)$ is an affine group scheme over $\K$. We have a surjective morphism of Hopf algebras $A\to A/I$ and hence morphism of group schemes $f :H\to G^{alg}$ which is injective on $\K$-points. Denote by $f_\K$ the morphism induced by $f$ on $\K$-points. $f_\K(H(\K))$ contains $\iota(G)$ and is equal to $V(I)$. Hence, we have a morphism $\iota':G\to H(\K)$ such that $f_\K\circ \iota'=\iota$ and by the previous lemma $f_\K(H(\K))$ is the closure of $\iota(G)$ for the Zariski topology. By the universal property of $\iota$ there exist a unique morphism $g: G^{alg}\to H$ such that $g_\K\circ \iota=\iota'$. Notice that $f_\K\circ g_\K : G^{alg}(\K)\to G^{alg}(\K)$ satisfies $f_\K\circ g_\K \circ \iota=\iota$. By the uniqueness in the universal property $f\circ g=\mathrm{id}_{G^{alg}}$. It follows that $f_\K\circ g_\K=\mathrm{id}_{G^{alg}(\K)}$ and hence $f_\K$ is surjective. Therefore, $f_\K(H(\K))=G^{alg}(\K)$. We have noted earlier in the proof that $f_\K(H(\K))$ is the closure of $\iota(G)$ for the Zariski topology. We deduce that $\iota(G)$ is dense in $G^{alg}(\K)$ for the Zariski topology.
\end{proof}
 \begin{remark}
We did identify $G^{alg}$ to $Hom_{Alg_{\K}}(A,-)$ to use the Zariski topology. One can transport the Zariski topology to $G^{alg}(\K)$. This does not depend on the identification. Indeed if $G^{alg}\to Hom_{Alg_{\K}}(B,-)$ is another identification, by Yoneda's lemma we have an isomorphism $A\to B$ and hence a homeomorphism $Hom_{Alg_{\K}}(B,\K)\to Hom_{Alg_{\K}}(A,\K)$.
\end{remark}

\section{Proof of the main results}
We have used in the first section the notation $T_n$ to designate the trivial quandle on the set $\{1,\dots,n\}$. We use ideas from \cite{MM} to prove the following proposition.
\begin{proposition}
Let $G$ and $H$ be isoclinic finite groups.  There exists a quandle $Q$ and positive integers $n$ and $m$ such that $Conj(G)\simeq T_n \times Q$ and $Conj(H)\simeq T_m \times Q$.
\end{proposition}
\begin{proof}
Let $K$ be a group. Denote by $Z(K)$ the center of $K$ and by $W(K)$ the abelianisation of $K/Z(K)$. Take $s$ a section $W(K) \to K$. Since $W(K)$ is naturally isomorphic to $K/Z(K)K'$, where $K'$ is the derived subgroup of $K$, any element of $K$ can be written uniquely as $ks(w)$ for $k\in Z(K)K'$ and $w\in W(K)$. Now there exists $Z_0(K) \subset Z(K)$ such that any element of $Z(K)K'$ can be written uniquely as $zk'$ with $z\in Z_0(K)$ and $k'\in K'$. We deduce that the distinct elements of $K$ are the elements $zk's(w)$ for $(z,k',w)\in Z_0(K)\times K' \times W(K)$. Set $Q_{K,s}=\{k's(w)\vert k'\in K',w\in W(K)\}$. Notice that for $(k_1',w_1),(k_2',w_2) \in K'\times W(K)$ :
 $$(k_1's(w_1))(k_2's(w_2))(k_1's(w_1))^{-1}=[k_1's(w_1),k_2's(w_2)]k_2's(w_2).$$
Since $[k_1's(w_1),k_2's(w_2)]k_2'$ lies in $K'$, $Q_{K,s}$ is a subquandle of $Conj(K)$. Since the elements of $Z_0(K)$ act trivially in $Conj(K)$ and any element can be written as $zq$ with $z\in Z_0(K)$ and $q\in Q_{K,s}$, we have a quandle isomorphism $Z_0(K)\times Q_{K,s} \to Conj(K)$. We hence have that $Conj(K)\simeq T_{l_K}\times Q_{K,s}$ for some $l_K$.  Now let $G$ and $H$ be two isoclinic group. Let $(\alpha,\psi)$ be the pair of isomorphisms $\alpha : G/Z(G)\to H/Z(H)$ and $\psi :G' \to H'$. Denote by $\alpha_{ab} : W(G) \to W(H)$ the isomorphism induced by $\alpha$. Fix $s_G:W(G) \to G$ and choose $s_H:W(H) \to H$ such :
$$\alpha(\overline{s_G(w)})=\overline{s_H(\alpha_{ab}(w))},$$
for $w\in W(G)$ and where the overline is for classes in $G/Z(G)$ and $H/Z(H)$. The map $f :Q_{G,s_G} \to Q_{H,s_H}$ given by :
$$f(k's_G(w))=\psi(k')s_H(\alpha_{ab}(w)),$$
for $(k',w)\in G'\times W(G)$ is clearly bijective. One can show that it is a quandle morphism as done in the computations of theorem 1.3 of \cite{MM}. We have therefore that $Q_{G,s_G}\simeq Q_{H,s_H}$. The proposition is obtained from this using for $K=G,H$ the fact seen earlier in the proof that $Conj(K)\simeq T_{l_K} \times Q_{K,s}$. 
\end{proof}
 
\begin{proposition}
Let $G$ be a finite group and $\tilde G$ be a finite CP central extension of $G$. Then $Conj(\tilde G)\simeq T_n\times Conj(G)$ for some $n>0$.
\end{proposition}
\begin{proof}
For each conjugacy class $C$ of $G$ pick a representative $g_C\in G$. For each $g_C$ pick a lift $s(g_C)$ to $\tilde G$. For $h\in G$ pick a lift $\tilde h$. Set $s_{h,g_C}=\tilde{h}s(g_C)\tilde{h}^{-1}$. Since the extension is central $s_{h,g_C}$ does not depend on the choice of the lift. Since the extension is a central CP extension if $hg_Ch^{-1}=gg_Cg^{-1}$ then $s_{h,g_C}=s_{g,g_C}$. Indeed, in this case $g^{-1}h$ lies in the centralizer of $g_C$ and $ \tilde g ^{-1}\tilde h$ lies therefore in the centralizer of $s(g_C)$. Hence, we have a well defined map $s :G \to \tilde{G}$ given by 
$$s(hg_Ch^{-1})=s_{h,g_C}.$$
Now $$s(ghg_Ch^{-1}g^{-1})=\tilde{gh} s(g_C) \tilde{gh}^{-1}=\tilde g \tilde h s(g_C) \tilde h^{-1} \tilde g^{-1}=\tilde g s(hg_Ch^{-1}) \tilde g^{-1}=s(g)s(hg_Ch^{-1})s(g)^{-1}.$$
This proves that $s : Conj(G) \to Conj(\tilde G)$ is an injective quandle morphism. Now the elements of $\tilde G$ are the distinct elements $zs(g)$ for $z$ lying in the central subgroup $\ker( \tilde G\to G)$ and $g\in G$. The proposition follows. 
\end{proof}
\begin{proposition}\label{procon}
Let $G$ and $H$ be finite groups having the same number of conjugacy classes. Assume that $\tilde G$ and $\tilde H$ are isoclinic finite CP central extensions of $G$ and $H$ respectively. The quandles $Conj(G)$ and $Conj(H)$ are isomorphic.
\end{proposition}
\begin{proof}
By the last two propositions, there exists integers $n_G,m_G,n_H,m_H$ and a quandle $Q$ such that : 
$$Conj(\tilde G) \simeq T_{n_G} \times Conj(G) \simeq T_{m_G}\times Q$$
and $$Conj(\tilde H) \simeq T_{n_H}\times Conj(H) \simeq T_{m_H} \times Q.$$
If we denote by $o_X$ the number of orbits of the quandle $X$. We get using the last two equations and proposition \ref{orpro} that :
$$\frac{n_G}{m_G}=\frac{o_Q}{o_{Conj(G)}}\quad \text{and} \quad \frac{n_H}{m_H}=\frac{o_Q}{o_{Conj(H)}}$$
Since $G$ and $H$ have the same number of conjugacy classes and the orbits of $Conj(K)$ for $K$ a group are conjugacy classes, we get that :
$$\frac{n_G}{m_G}=\frac{n_H}{m_H}.$$
Recall, from section $1$, that we can assign to a quandle $X$ a relation structure $RS_X$ of type $(3)$. From what we have seen in the first section and the isomorphism equations of the proof, we get for $R$ a relation structure of type $(3)$ that :
$$Hom(R,RS_{Conj(\tilde G)})\simeq Hom(R, RS_{T_{n_G}})\times Hom(R,RS_{Conj(G)}) \simeq Hom(R,RS_{T_{m_G}}) \times Hom(R,RS_Q)$$
and 
$$  Hom(R,RS_{Conj(\tilde H)})\simeq Hom(R, RS_{T_{n_H}})\times Hom(R,RS_{Conj(H)}) \simeq Hom(R,RS_{T_{m_H}}) \times Hom(R,RS_Q).$$
Since as we have seen in section $1$, $\vert Hom(R,RS_{T_l}) \vert=l^{r}$ for some positive integer $r$ depending only on $R$. We get from the last bijections that :
$$\vert Hom(R,RS_{Conj(G)})\vert =(\frac{m_G}{n_G})^r\vert Hom(R,RS_Q)\vert, $$
and that $$ \vert Hom(R,RS_{Conj(H)})\vert =(\frac{m_H}{n_H})^r\vert Hom(R,RS_Q)\vert.$$ But as we have seen in this proof $\frac{n_G}{m_G}=\frac{n_H}{m_H}$ and therefore, for any relational structure $R$ of type $(3)$ :
$$\vert Hom(R,RS_{Conj(G)})\vert=\vert Hom(R,RS_{Conj(H)})\vert.$$
It follows from what we have seen in section $1$, that the quandles $Conj(G)$ and $Conj(H)$ are isomorphic. We have proved the proposition.
\end{proof}
\begin{proposition}\label{procar}
Let $G$ and $H$ be finite groups having the same cardinal. Assume that $\tilde G$ and $\tilde H$ are isoclinic finite CP central extensions of $G$ and $H$ respectively. The quandles $Conj(G)$ and $Conj(H)$ are isomorphic.
\end{proposition}
\begin{proof}
We adapt the proof of the previous proposition by remarking that :
$$\frac{n_G}{m_G}=\frac{\vert Q\vert }{\vert Conj(G)\vert} \quad \text{and} \quad \frac{n_H}{m_H}=\frac{\vert Q\vert }{\vert Conj(H)\vert},$$
and hence both numbers are equal if $G$ and $H$ have the same cardinal.
\end{proof}
As in the first section, we will denote by $A(G)$ the enveloping group of $Conj(G)$.
\begin{proposition}\label{proCP}
Let $G$ be a finite group.
\item[1)] There exists a finite CP central extension $\tilde G$ of $G$ with $\tilde G$ isoclinic to $A(G)$.
\item[2)] A CP cover of $G$ is isoclinic to $A(G)$.
\end{proposition}
\begin{proof}
$1)$ follows from $2)$. We prove $2)$. Recall (proposition \ref{cent}) that we have a central CP extension : $$1\to Z \to A(G) \overset{\pi}{\to} G\to 1,$$
 with $Z$ a finitely generated abelian group. Write $Z=Z_F\bigoplus Tor(Z)$ where $Z_F$ is a free abelian group and $Tor(Z)$ is the torsion of $Z$.  Since the extension we have is central CP, the quotient extension : 
$$1\to Z/Z_F \to A(G)/Z_F \to G \to 1,$$ 
is a central CP extension. It follows from proposition \ref{torBog}, that the last central CP extension is stem and has nucleus isomorphic to $B_0(G)$ the Bogomolov multiplier of $G$. This proves that $A(G)/Z_F$ is a CP cover of $G$. Since $Z_F$ does not intersect the derived group $A(G)'$ of $A(G)$ (proposition \ref{torBog}), the projection $f :A(G) \to A(G)/Z_F$ induces an isomorphism $\psi $ on derived subgroups. Now take an element $z$ in the center of $A(G)/Z_F$ its image in $G$ is central hence its lift to $A(G)$ is central since $A(G) \to G$ is a CP central extension. It follows that the preimage under $f$ of the center of $A(G)/Z_F$ is the center of $A(G)$ and therefore $f$ induces an isomorphism $\alpha : A(G)/Z(A(G)) \to (A(G)/Z_F)/Z(A(G)/Z_F)$, where $Z(K)$ is the center of $K$. The isomorphisms $(\psi, \alpha)$ are both induced by $f$ and hence are compatible and give an isoclinism between $A(G)$ and $A(G)/Z_F$ which is as we have proved a CP cover of $G$. This proves the proposition since two CP covers of the same group are isoclinic, as we have seen in the first section. We note that to obtain $1)$, we don't need to know that $Tor(Z)$ is isomorphic to $B_0(G)$, we only need to know that $Z_F\cap A(G)'=1$ and that $Tor(Z)$ is finite but this follows from proposition \ref{abder}.
\end{proof}
\begin{theorem}
Let $G$ and $H$ be two finite groups. $Conj(G)$ and $Conj(H)$ are isomorphic quandles if and only if the following two conditions are met :
\item[1)] $\vert G \vert =\vert H \vert$.
\item[2)] $G$ and $H$ have isoclinic CP covers .
\end{theorem}
\begin{proof}
If the two conditions are met then by proposition \ref{procar}, $Conj(G)$ and $Conj(H)$ are isomorphic. Now assume that $Conj(G)$ and $Conj(H)$ are isomorphic. Clearly $\vert G \vert =\vert H \vert$. Moreover, $A(G)$ and $A(H)$ are isomorphic and hence isoclinic. Since isoclinism is a transitive relation, it follows from $2)$ of the last proposition that a CP cover of $G$ and a CP cover of $H$ are isoclinic.
\end{proof}
\begin{theorem}
Let $G$ and $H$ be two finite groups. $Conj(G)$ and $Conj(H)$ are isomorphic quandles if and only if $A(G)$ is isomorphic to $A(H)$.
\end{theorem}
\begin{proof}
If $Conj(G)$ and $Conj(H)$ are isomorphic, it follows from the definition of enveloping groups that $A(G)$ and $A(H)$ are isomorphic. Now assume that $A(G)$ and $A(H)$ are isomorphic. By $1)$ proposition \ref{abder} $G$ and $H$ have the same number of conjugacy classes. By $1)$ of proposition \ref{proCP}, $G$ and $H$ have isoclinic finite CP central extensions. The last two conditions imply by proposition \ref{procon} that $Conj(G)$ and $Conj(H)$ are isomorphic as quandles. We have completed the proof of the theorem.
\end{proof}
For $G$ a finite group we will denote by $A(G)^{alg}$ the algebraic completion of $A(G)$ over $\C$ as constructed and denoted in section $1$.  As we have seen in section $1)$ we have a universal map $\iota : A(G)\to A(G)^{alg}(\C)$. We will use also the central CP extension :
 $$1\to Z \to A(G) \overset{\pi}{\to} G\to 1,$$
encountered in section $1$ (proposition \ref{cent}).

 \begin{proposition}\label{lem:alg}
\item[1)] $\iota : A(G)\to A(G)^{alg}(\C)$ is injective.
\item[2)] $\pi:A(G)\to G$ extends to $\pi^{alg}:A(G)^{alg}(\C)\to G$.
\item[3)] The kernel  $U$ of $\pi^{alg}$ is central, and $A(G)^{alg}(\C)=\iota(A(G))U$.
\item[4)] $\pi^{alg}$ is CP, $Z(A(G)^{alg}(\C))=(\pi^{alg})^{-1}(Z(G))$, where $Z(K)$ is for the center of $K$.

\end{proposition}
\begin{proof}
By proposition \ref{repfait}, $A(G)$ admits a faithful finite dimensional representation. Since $GL_V$ for $V$ finite dimensional is affine the faithful representation of $A(G)$ factors through the universal map $\iota$ and hence $\iota$ is injective. This proves $1)$. We prove $2)$. Since $G$ is finite, there exists an affine group scheme $\underline{G}$ over $\C$ with $\underline{G}(\C) \simeq G$ (\cite[§2.3]{wat}). Therefore by the universal property of $\iota$, $\pi$ extends to $\pi^{alg}:A(G)^{alg}(\C)\to G$. We prove $3)$. We will consider the Zariski topology on $A(G)^{alg}(\C)$. The centralizer of an element in $A(G)^{alg}(\C)$ is a closed subgroup with respect to the Zariski topology. Indeed the centralizer of $x$ is the preimage of $\{1\}$ (closed set) with respect to the continuous map $y\mapsto xyx^{-1}y^{-1}$. Therefore for $z\in Z$ (the kernel of $\pi$ which is central), the centralizer of $\iota(z)$ in $A(G)^{alg}(\C)$ is a closed subgroup containing $\iota(A(G))$. But as we have seen in section $1)$, $\iota(A(G))$ is dense in $A(G)^{alg}(\C)$. This gives the conclusion that $\iota(Z)$ is central in $A(G)^{alg}(\C)$. Since a centralizer is closed the intersection of centralizer is closed. Hence, the center of $A(G)^{alg}(\C)$ is closed. It follows that the Zariski closure $\bar C$ of $\iota(Z)$ is a central subgroup. Choose coset representatives $\gamma_1,\dots,\gamma_N$ of $Z$ in $A(G)$ with $\gamma_1=1$. Then $\iota(A(G))\subseteq\bigcup_i\iota(\gamma_i)\bar C$, which is a finite union of closed sets and hence is a closed set containing $\iota(A(G))$. By density of $\iota(A(G))$ in $A(G)^{alg}(\C)$, we have that: $$A(G)^{alg}(\C)=\bigcup_i\iota(\gamma_i)\bar C=\iota(A(G))\bar C.$$ The kernel of $\pi^{alg}$ is closed and contains $\iota(Z)$, so it contains $\bar C$ and hence $\pi^{alg}(\gamma_i\bar C)=\pi(\gamma_i)$. It follows that $\ker(\pi^{alg})=\bar C$. To see that $3)$ is true we put $U=\bar C$. We prove $4)$. If $g,g'$ commute in $G$ they have lifts $\tilde g$ and $\tilde g'$ in $A(G)$ that commute (we know that $\pi$ is CP). Clearly $\iota(\tilde g)$ and $\iota(\tilde g')$ commute. Hence, $\pi^{alg}$ is CP. The last part of $4)$ follows from the fact that $\pi^{alg}$ is a CP central extension. Indeed, if a CP extension is central any two lifts of two commuting element commute.

\end{proof}

\begin{proposition}\label{isoAG}
For $G$ finite, $A(G)$ and $A(G)^{alg}(\C)$ are isoclinic.
\end{proposition}
\begin{proof}
The morphism $\pi : A(G) \to G$ is a CP central extension. Therefore, $Z(A(G))=\pi^{-1}(Z(G))$, where $Z(K)$ is for the center of $K$. By $4)$ and $2)$ of the previous proposition $Z(A(G)^{alg}(\C))=(\pi^{alg})^{-1}(Z(G))$ and $\pi^{alg}\circ \iota =\pi$. It follows that $\iota^{-1}(Z(A(G)^{alg}(\C)))=Z(A(G))$ and $\iota$ induces an isomorphism $\alpha : A(G)/Z(A(G))\to A(G)^{alg}(\C)/Z(A(G)^{alg}(\C))$, where both groups are isomorphic to $G/Z(G)$. By $1)$ of the previous proposition $\iota$ induces an injective morphism on derived subgroups. By $3)$ of the previous proposition $A(G)^{alg}(\C)=\iota(A(G))U$ with $U$ central. Hence, the derived subgroup of $A(G)^{alg}(\C)$ is equal to the derived subgroup of $\iota(A(G))$. We have therefore that $\iota$ induces an isomorphism $\psi$ between the derived subgroup of $A(G)$ and the derived subgroup of $A(G)^{alg}(\C)$. The isomorphisms $\alpha$ and $\psi$ are compatible since they are induced by a group morphism $\iota : A(G)\to A(G)^{alg}(\C)$. This proves the proposition.
\end{proof}
Recall that for a tensor category $C$ the Picard group of $C$ is a group whose elements are isomorphism classes of invertible elements and whose product is induced by the tensor product. For $G$ a finite group, we will denote by $Rep(A(G))$ the tensor category of finite dimensional representations of $A(G)$ over $\C$.
\begin{proposition}
For $G$ a finite group, the Picard group of $Rep(A(G))$ is isomorphic to $(\C^\times)^{c(G)}$, where $c(G)$ is the number of conjugacy classes of $G$.
\end{proposition}
\begin{proof}
For a group $H$ the Picard group of $Rep(H)$ (finite dimensional representations over $\C$) is isomorphic to $Hom(H,\C^\times)\simeq Hom(H^{ab},\C^\times)$. We know (proposition \ref{abder}) that $A(G)^{ab}\simeq \Z^{c(G)}$ since the conjugacy classes are the orbits of $Conj(G)$. Therefore the Picard group of $Rep(A(G))$ is isomorphic to $Hom(\Z^{c(G)},\C^\times)\simeq (\C^\times)^{c(G)}$.
\end{proof}

For $G$ a finite group, we will denote by $Rep(Conj(G))$ the tensor category of finite dimensional representations of $Conj(G)$ over $\C$.
\begin{theorem}
For $G$ and $H$ two finite groups, $Conj(G)$ and $Conj(H)$ are isomorphic quandles if and only if $Rep(Conj(G))$ and $Rep(Conj(H))$ are tensor equivalent.
\end{theorem}
\begin{proof}
If $Conj(G)$ and $Conj(H)$ are isomorphic $Rep(Conj(G))$ and $Rep(Conj(H))$ are clearly tensor equivalent. We prove the converse assume that $Rep(Conj(G))$ and $Rep(Conj(H))$ are tensor equivalent. Since for $K$ a group $Rep(Conj(K))$ is tensor equivalent to $Rep(A(K))$ we have a tensor equivalence $F: Rep(A(G))\to Rep(A(H))$. Denote by $w_G$ and $w_H$ the forgetful functors into $Vec_\C$ of $Rep(A(G))$ and $Rep(A(H))$. Both functors $w_G$ and $w_H\circ F$ are fiber functors over $\C$ for the same Tannakian category $Rep(A(G))$ over $\C$. By theorem \ref{fibf}, $w_G$ and $w_H\circ F$ are isomorphic and hence $\underline{Aut}^\otimes(w_G)$ and $\underline{Aut}^\otimes(w_H\circ F)$ are isomorphic. Since $F$ is a tensor equivalence $\underline{Aut}^\otimes(w_H\circ F)$ and $\underline{Aut}^\otimes(w_H)$ are isomorphic. We hence have that $\underline{Aut}^\otimes(w_G)$ and $\underline{Aut}^\otimes(w_H)$ are isomorphic. Considering $\C$-points, we get an isomorphism $A(G)^{alg}(\C)\to A(H)^{alg}(\C)$. It follows from proposition \ref{isoAG} that $A(G)$ and $A(H)$ are isoclinic. By applying $1)$ of proposition \ref{proCP}, we deduce that $G$ and $H$ have isoclinic finite CP central extensions. Since $Rep(A(G))$ and $Rep(A(H))$ are tensor equivalent they have isomorphic Picard groups. It follows from the previous proposition (by comparing elements of order $2$ for instance) that the number of conjugacy classes of $G$ and $H$ are equal. From this and the fact that $G$ and $H$ have isoclinic finite CP central extensions, we deduce using proposition \ref{procon} that $Conj(G)$ and $Conj(H)$ are isomorphic. We have proved the theorem.
\end{proof}
\section*{AI tools}
The author used Claude Sonnet 5.5 during the proof process, to search the literature and to check the manuscript.


\begin{thebibliography}{99}
 

\bibitem{AG}
N. Andruskiewitsch, M. Gra\~na, From racks to pointed Hopf algebras,
Adv. Math. 178 (2003) 177--243.
\url{https://doi.org/10.1016/S0001-8708(02)00071-3}.

\bibitem{MAG}
H. Bass, A. Lubotzky, A.R. Magid, S. Mozes, The proalgebraic completion of rigid groups, Geom. Dedicata 95 (2002) 19--58.

\bibitem{Br}
E. Brieskorn, Automorphic sets and braids and singularities, in:
J.S. Birman, A. Libgober (Eds.), Braids (Santa Cruz, CA, 1986),
Contemp. Math., vol.~78, Amer. Math. Soc., Providence, RI, 1988,
pp.~45--115.

\bibitem{DM}
P. Deligne, J.S. Milne, Tannakian categories, \url{https://www.jmilne.org/math/xnotes/tc2018.pdf}, 2018 (accessed 5 December 2026).

\bibitem{rep}
M. Elhamdadi, E.M. Moutuou, Finitely stable racks and rack representations,
Comm. Algebra 46 (2018) 4787--4802.
\url{https://doi.org/10.1080/00927872.2018.1455102}.

\bibitem{JP}
P. Jedli\v{c}ka, A. Pilitowska, A. Zamojska-Dzienio, Distributive biracks
and solutions of the Yang--Baxter equation, Int. J. Algebra Comput. 30
(2020) 667--683.
\url{https://doi.org/10.1142/S0218196720500150}.

\bibitem{Jez}
U. Jezernik, P. Moravec, Commutativity preserving extensions of groups, Proc. Roy. Soc. Edinburgh Sect. A 148 (2018) 575--592. \url{https://doi.org/10.1017/S0308210517000270}.

\bibitem{DJ}
D. Joyce, A classifying invariant of knots, the knot quandle,
J. Pure Appl. Algebra 23 (1982) 37--65.
\url{https://doi.org/10.1016/0022-4049(82)90077-9}.

\bibitem{leb}
V. Lebed, Conjugation groups and structure groups of quandles,
J. Group Theory 29 (2026).

\bibitem{lebVen}
V. Lebed, L. Vendramin, On structure groups of set-theoretic solutions to
the Yang--Baxter equation, Proc. Edinb. Math. Soc. 62 (2019) 683--717.
\url{https://doi.org/10.1017/S0013091518000548}.

\bibitem{Lov}
L. Lov\'asz, Operations with structures, Acta Math. Acad. Sci. Hungar. 18 (1967) 321--328.

\bibitem{MM}
M. Maassarani, Isoclinic groups and conjugacy quandles, arXiv:2606.22554 (2026).

\bibitem{MM1}
M. Maassarani, On quandle linear representations, arXiv:2605.12692 (2026).

\bibitem{Ma}
S.V. Matveev, Distributive groupoids in knot theory, Mat. Sb. (N.S.)
119(161) (1982) 78--88 (in Russian); English transl.: Math. USSR-Sb. 47
(1984) 73--83.
\url{https://doi.org/10.1070/SM1984v047n01ABEH002630}.

\bibitem{wat}
W.C. Waterhouse, Introduction to Affine Group Schemes, Grad. Texts in Math., vol. 66, Springer, New York, 1979.

\bibitem{wi}
M. Wibmer, A remark on torsors under affine group schemes, Transform. Groups 30 (2025) 447--454. \url{https://doi.org/10.1007/s00031-022-09767-z}.

\end{thebibliography}
 \end{document}